\documentclass[framed]{customarticle}

\newcommand{\Lstroke}{{\fontencoding{T1}\selectfont\char138}}
\DeclareUnicodeCharacter{0141}{\Lstroke}

\title{Exact Worst-Case Rates for (Proximal) Gradient Descent \\ under a Polyak-{\Lstroke}ojasiewicz Inequality}

\author{
Daniel Cortild$^{1}$ \orcidCortild (\texttt{daniel.cortild@maths.ox.ac.uk}) \\ Lucas Ketels$^{2,3}$ \orcidKetels (\texttt{lucas.ketels@rug.nl}) \\ \\
\small{$^{1}$Mathematical Institute, University of Oxford, United Kingdom} \\
\small{$^{2}$Université Paris Cité and Sorbonne Université, Paris, France} \\
\small{$^{3}$Bernouilli Institute, University of Groningen, The Netherlands}}

\date{Last Compiled: \today}

\begin{document}

\maketitle

\begin{abstract}
    \noindent We show that gradient descent on $L$-smooth functions satisfying the Polyak-{\Lstroke}ojasiewicz (PL) inequality with constant $0<\mu<L$ has the same exact worst-case objective-gap contraction rate as on $L$-smooth and $\mu$-strongly convex functions, in two constant step-size regimes. This contraction factor is $\max\{1-\gamma \mu; \gamma L-1\}^2$ for $\gamma L\in (0, 1]\cup [2-\mu/L, 2)$. The analysis uses a novel two-point characterization of the PL inequality, and additionally provides an upper bound of the contraction factor in the middle regime, where no tightness is claimed. We also determine the exact worst-case objective-gap contraction of proximal-gradient descent when the objective is the sum of an $L$-smooth weakly convex function and a convex function, and satisfies a subgradient PL inequality. For step-sizes $\gamma L\le 1$, the factor matches exactly the one obtained when the sum is strongly convex. To the best of our knowledge, this work improves upon known bounds for both methods in the studied regimes, and is the first to establish that they perform no worse on PL functions than on strongly convex functions, at least in certain step-size regimes. 
\end{abstract}
% \tableofcontents

% \section{Introduction}

% \begin{problem} \label{pb:main}
%     Let $f:\mathcal H \to \R$ a $L$-smooth function that satisfy the Polyak-Lojasiewicz (PL) inequality with constant $0< \mu < L$, and $\argmin f \neq \emptyset$. The problem is
%     \[
%     \min_{x \in \mathcal{H}}f(x).
%     \]
% \end{problem}

% \section{Proposition Vibes?}

\section{Introduction}

We say a function $f\colon \H\to \R$ satisfies a \textit{Polyak-{\Lstroke}ojasiewicz} (PL) inequality \cite{NASLojasiewicz1963,polyak_gradient_1963} with parameter $\mu>0$ if
\begin{equation}\tag{PL}\label{eq:PL}
    f(x)-\inf f\le \frac{1}{2\mu}\|\nabla f(x)\|^2\quad \text{for all $x\in \H$},
\end{equation}
where $\H$ is a real Hilbert space with associated inner product $\langle \cdot, \cdot \rangle$ and induced norm $\|\cdot\|$. In particular, we note that any critical point must be a global minimizer. This assumption implicitly enforces $\inf f>-\infty$, but does not enforce a minimizer to exist. In contrast, a function $f\colon \H\to \R$ is \textit{strongly convex} with parameter $\mu>0$ if
\begin{equation}\tag{SC}
    f(y)-f(x)\ge \langle \nabla f(x), y-x\rangle +\frac{\mu}{2}\|x-y\|^2\quad \text{for all $x, y\in \H$}.
\end{equation}
It is a simple exercise to show that any $\mu$-strongly convex function satisfies \eqref{eq:PL} with the same parameter $\mu$. However, \eqref{eq:PL} is a weaker notion, as it does not exclude multiple minimizers, and allows for some degree of nonconvexity \cite{karimi_linear_2016}. For a recent overview of how different function classes are related to PL, we refer to \cite{karimi_polyaklojasiewicz_2026}.

\textbf{Gradient Descent under PL.}
Since PL is implied by strong convexity, rates for any algorithm cannot be smaller on the class of PL functions than on the class of strongly convex functions. The exact worst-case rate of gradient descent on strongly convex functions has been developed through the \textit{Performance Estimation Problem} \cite{drori_performance_2014,taylor_exact_2017}, quantifying the worst-case rates on various function classes and using various performance metrics \cite{abbaszadehpeivasti_exact_2022,uschmajew_note_2022,rotaru_exact_2024}. Specifically, it was shown in \cite{taylor_exact_2018} that 
\[
    \sup\left\{\frac{f(x_k)-\inf f}{f(x_0)-\inf f}\quad \colon \quad \text{$f$ is $L$-smooth and $\mu$-strongly convex}, ~ x_0\in \H\right\}=\max\{1-\gamma \mu; \gamma L-1\}^{2k},
\]
where $(x_k)$ is generated through gradient descent with constant step-size $\gamma\in (0, 2/L)$. Unfortunately, the techniques used do not translate to functions satisfying \eqref{eq:PL}, as interpolation conditions for such functions are not known \cite{hong_multistep_2026}. 

In this paper, we study the worst-case objective-gap contraction rate for gradient descent under $L$-smoothness and \eqref{eq:PL} with parameter $\mu>0$. We show that the exact worst-case rate is $(1-\mu/L)^2$ when $\gamma L=1$, the same as under strong convexity. More precisely, we show that for all constant small step-sizes $0<\gamma L\le 1$, and large enough step-sizes ${2-\mu/L}\le \gamma L< 2$, the rate matches exactly the tight rate of strongly convex functions. In the middle regime, where ${1}\le \gamma L\le {2-\mu/L}$, we improve upon previous rates, but do not match the one of strongly convex functions, and leave tightness as an open problem. To the best of our knowledge, our results provide improved rates for all step-sizes, and this work is the first to show that gradient descent performs no worse on functions satisfying \eqref{eq:PL} than on strongly convex functions, at least in certain step-size regimes.

% Single-panel version of F_rates_v3.tex (mu/L = 0.5 only), wrapped on the left of the text.
%
% Preamble:
%   \usepackage{wrapfig}
%   \usepackage{pgfplots}
%   \pgfplotsset{compat=1.18}
%
% Usage: put \input{F_rates_v4} directly BEFORE the paragraph that should flow
% around the figure (no blank line needed after it), and remove \input{F_rates_v3}.
% The first argument [20] is the number of text lines kept narrow next to the figure;
% lower or raise it if the paragraph or the caption changes length.
%
% The legend is stored via `legend to name` and shown with \pgfplotslegendfromname
% (not \ref, which hyperref would turn into a link); it appears after the second LaTeX run.
\begin{wrapfigure}{r}{0.5\textwidth}
  \vspace{-\intextsep}
  \centering
  \definecolor{cOurs}{HTML}{2A78D6}
  \definecolor{cSC}{HTML}{EB6834}
  \definecolor{cKNS}{HTML}{1BAF7A}
  \definecolor{cADZ}{HTML}{EDA100}
  \definecolor{cHL}{HTML}{E87BA4}
  \definecolor{cRHT}{HTML}{008300}
  % \definecolor{cOurs2}{HTML}{7A3FC2}
  \begin{tikzpicture}[
      declare function={
        % L = 1, \m = mu/L, k = L/mu, x = gamma L, s = x - 1
        hlR(\s,\k) = sqrt(2*(\k+1)*\s*\s + 2*(\k-1)*(2*\k+1));
        hl(\x,\m)  = ifthenelse(\x <= 1,
                       ((\x-1)^2 + 2*(1/\m-1))/(2/\m+1)
                         * (hlR(\x-1,1/\m) + abs(\x-1))/(hlR(\x-1,1/\m) - abs(\x-1)),
                       1 + ((\x-1)^2 - 1)*((\x-1) + 3)/((\x-1) + 2/\m + 1));
        adz(\x,\m) = ifthenelse(\x <= sqrt(3), hl(\x,\m),
                       (1/\m)*(\x-1)^2/(1 + (1/\m-1)*(\x-1)^2));
        ours(\x,\m) = ifthenelse(\x <= 1, (1 - \m*\x)^2,
                        ifthenelse(\x >= 2-\m, (1 - \x)^2, 1 - \m*\x*(3 - \x - \m)));
        % Theorem 4.1: middle branch until it meets (1 - gamma L)^2 at gamma-bar
        ours2(\x,\m) = ifthenelse(\x <= 1, (1 - \m*\x)^2,
                         max(1 - \m*\x*(3 - \x - \m) - (\x - 1)*(1 - \m)^2*\m/2, (1 - \x)^2));
        sc(\x,\m)  = max(1 - \m*\x, \x - 1)^2;
        kns(\x,\m) = 1 - \m*\x*(2 - \x);
      }]
    \begin{axis}[
        width=0.5\textwidth, height=0.3\textwidth,
        xmin=0, xmax=2, ymin=0, ymax=1.03,
        xlabel={Normalized Step-Size ($\gamma L$)},
        ylabel={Per-Step Rate},
        xlabel style={yshift=2pt},
        ylabel style={yshift=-4pt},
        title style={font=\small, yshift=-4pt},
        xtick={0,0.5,1,1.5,2},
        xticklabels={$0$,$0.5$,$1$,$1.5$,$2$},
        ytick={0,0.25,0.5,0.75,1},
        yticklabels={$0$,,$0.5$,,$1$},
        tick label style={font=\scriptsize},
        label style={font=\small},
        axis lines*=left,
        axis line style={gray!70},
        tick style={gray!70},
        major tick length=2pt,
        ymajorgrids, grid style={gray!15},
        domain=0.001:1.999, samples=241,
        no markers,
        every axis plot/.append style={line width=0.9pt, line join=round, line cap=round},
        legend image post style={xscale=0.6},
        clip=false,
        % ---------------- mu/L = 0.5 ----------------
        title={$\mu/L = 0.5$},
        legend to name=ratesleg,
        legend style={font=\footnotesize, draw=none, fill=none,
                      /tikz/every odd column/.append style={column sep=0.5pt},
                      /tikz/every even column/.append style={column sep=5pt}},
        legend cell align=left,
        legend columns=1,
      ]
      \draw[gray!35, densely dashed, thin] (axis cs:1,0) -- (axis cs:1,1.03);
      \addplot[cKNS] {kns(x,0.5)};
      \addlegendentry{Karimi et al. (2016) \cite{karimi_linear_2016}}
      \addplot[cADZ] {adz(x,0.5)};
      \addlegendentry{Abbaszadehpeivasti et al. (2023) \cite{abbaszadehpeivasti_conditions_2023}}
      \addplot[cRHT, dash dot] coordinates {
        (0,1) (0.05,0.9509) (0.1,0.9034) (0.15,0.8577) (0.2,0.8136) (0.25,0.7712)
        (0.3,0.7304) (0.35,0.6913) (0.4,0.6537) (0.45,0.6178) (0.5,0.5834)
        (0.55,0.5506) (0.6,0.5193) (0.65,0.4894) (0.7,0.4611) (0.75,0.4342)
        (0.8,0.4087) (0.85,0.3846) (0.9,0.3618) (0.95,0.3404) (1,0.3202)
        (1.05,0.3138) (1.1,0.3128) (1.15,0.3177) (1.2,0.3284) (1.25,0.3442)
        (1.3,0.3647) (1.35,0.3893) (1.4,0.4175) (1.45,0.4492) (1.5,0.4841)
        (1.55,0.5222) (1.6,0.5632) (1.65,0.6078) (1.7,0.6599) (1.75,0.7200)
        (1.8,0.7805) (1.85,0.8389) (1.9,0.8950) (1.95,0.9488) (2,1)
      };
      \addlegendentry{Rubbens et al. (2026) \cite{rubbens_constructive_2026}}
      \addplot[cHL, dashed] {hl(x,0.5)};
      \addlegendentry{Hong and Ling (2026) \cite{hong_multistep_2026}}
      % drawn below the Theorem curve as in F_rates_v3; its legend entry is added after it
      \addplot[cSC, dotted, line width=1.3pt, line cap=butt, forget plot] {sc(x,0.5)};
      \addplot[cOurs, line width=1.5pt] {ours(x,0.5)};
      \addlegendentry{Theorem~\ref{thm:GD}}
      \addlegendimage{no markers, cSC, dotted, line width=1.3pt, line cap=butt}
      \addlegendentry{Strongly Convex Baseline}
      % \addplot[cOurs2, line width=1.5pt] {ours2(x,0.5)};
    \end{axis}
  \end{tikzpicture}

  \vspace{2pt}
  \pgfplotslegendfromname{ratesleg}
  \caption{Worst-case per-step contraction of gradient descent with fixed step size $\gamma$ for $L$-smooth functions satisfying \eqref{eq:PL} with parameter $\mu$.}
  \vspace{-2\baselineskip}
  \label{fig:rates}
\end{wrapfigure}
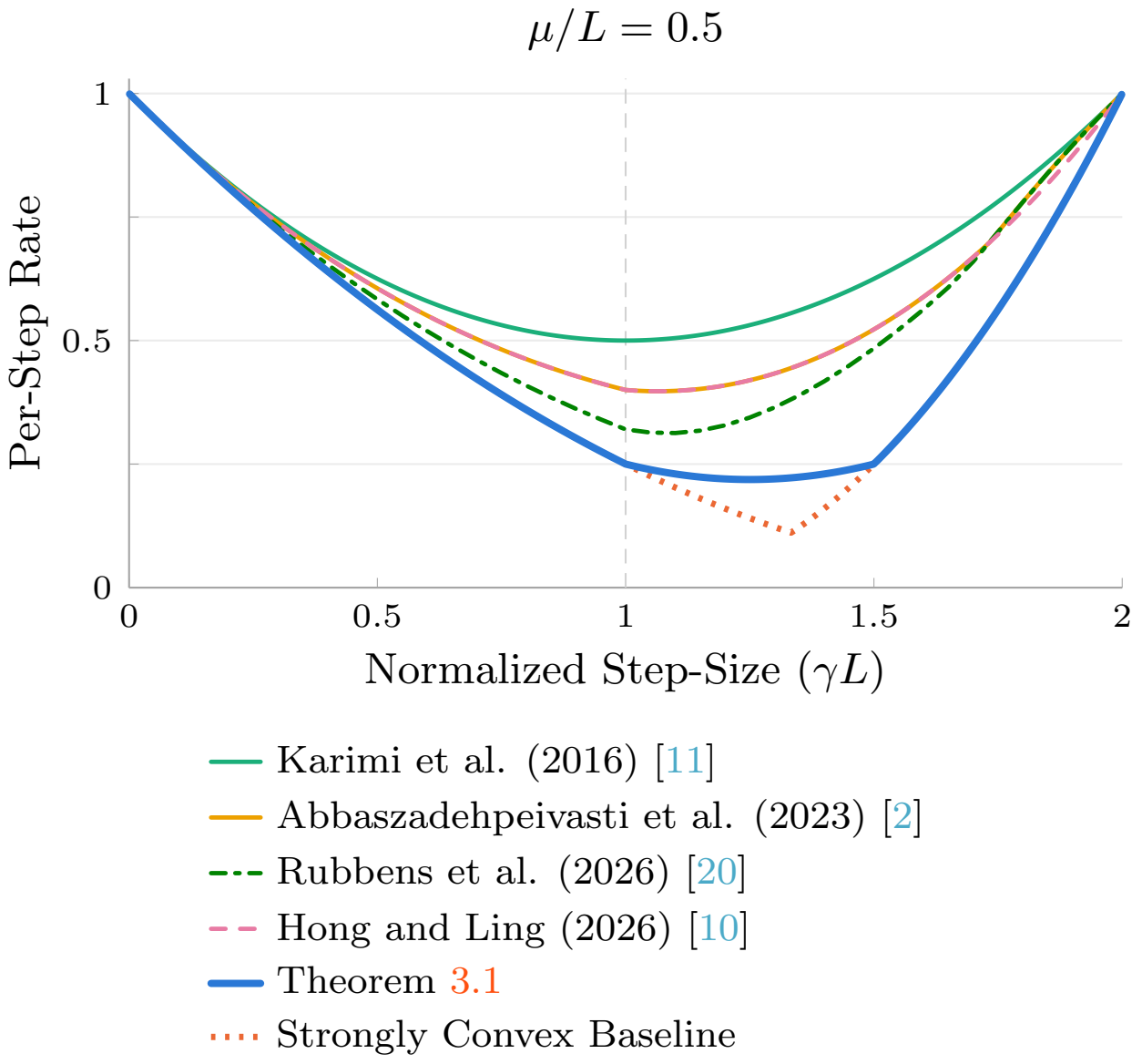

Many results have studied the convergence rate of gradient descent under \eqref{eq:PL} and $L$-smoothness. We mention the results in \cite{karimi_linear_2016}, which provide the standard bounds known since the introduction of the condition. This rate was improved by considering a relaxation of the \textit{Performance Estimation Problem} in \cite{abbaszadehpeivasti_conditions_2023}, of which a multi-step approach was taken in \cite{hong_multistep_2026}. Improved conditions for qualifying \eqref{eq:PL} were given in \cite{rubbens_constructive_2026}, yielding improved rates.\footnote{Paper \cite{rubbens_constructive_2026} showed strengthened necessary conditions for $L$-smooth functions satisfying \eqref{eq:PL}. The rate shown in Figure \ref{fig:rates} is achieved by adding these conditions to a worst-case PEP implementation in PEPit \cite{goujaud_pepit_2024}, similarly to \cite{abbaszadehpeivasti_conditions_2023}.} Though most of these works sought tight rates, they considered relaxations of the PEP, thus not guaranteeing tight rates. Our result is tight in the outer step-size regimes, as it matches the lower bound imposed by the strongly convex function class. We summarize the mentioned rates in comparison to Theorem \ref{thm:GD}, in Figure \ref{fig:rates}.

It was recently shown that, asymptotically and locally, gradient descent under \eqref{eq:PL} and $C^2$ achieves the same rate as under strong convexity \cite{kassing_optimal_2026}. In this paper, we focus on global non-asymptotic rates for $C^{1,1}$ functions.

\textbf{Proximal-Gradient Descent under PL.}
We moreover study the proximal-gradient method for composite optimization. Under the assumption that the composite objective is strongly convex, the PEP methodology has again closed the optimal convergence rate question \cite{taylor_exact_2018}. We consider the sum of a smooth and weakly convex function and of a convex function, where the sum satisfies a subgradient PL inequality \eqref{eq:PLsub}, and show that proximal-gradient descent exhibits the same convergence rate as if their sum were strongly convex, for step-sizes $\gamma\le \tfrac1L$. A previous bound studied the case where both functions were convex \cite[Theorem 4.2]{garrigos_convergence_2023}, and a subsequent work analyzed the weakly convex case through a relaxation of the PEP problem \cite[Theorems 1 and 3]{kong_linear_2025}. We present their results in comparison to ours in Table \ref{tab:comp_PGD}, and show that our result is tight, though it only covers step-sizes $\gamma L\le 1$.

\begin{table}[H]
    \centering
    \begin{tabular}{c|ccc} 
        & Garrigos et al. (2023) \cite{garrigos_convergence_2023} & Kong et al. (2025) \cite{kong_linear_2025} & Theorem \ref{thm:PGD} \\ \hline 
        \rule{0pt}{1.8em} Convex $L$-smooth $f$ & $\dfrac{1}{1+\gamma \mu(2-\gamma L)}$ & $\dfrac{1}{1+2\gamma \mu}$ & $\dfrac{1}{(1+\gamma \mu)^2}$\\
        \rule{0pt}{1.8em} $L$-smooth $f$ & - & $\dfrac{(1+\gamma L)^2}{(1+\gamma L)^2+\gamma \mu (2+\gamma L)}$ & $\left(\dfrac{1+\gamma L}{1+\gamma L+\gamma \mu}\right)^2$
    \end{tabular}
    \caption{Worst-case per-step contraction of proximal-gradient descent with fixed step size $\gamma\le \tfrac1L$ for composite functions satisfying \eqref{eq:PLsub} with parameter $\mu$.}
    \label{tab:comp_PGD}
\end{table}
\vspace{-2em}

\textbf{Generalizations.} In this paper, we focus on the PL inequality as written in \eqref{eq:PL}. We note that more general variants exist, which also yield convergence guarantees for first-order methods \cite{attouch_proximal_2010,frankel_splitting_2015,bolte_error_2017}. We do not focus on these classes of functions, and restrict ourselves to Inequality \eqref{eq:PL}, or \eqref{eq:PLsub} in the nonsmooth case.

\textbf{Structure.} In Section \ref{sec:twopoint}, we introduce a novel two-point characterization of functions satisfying \eqref{eq:PL}. This characterization is central to providing our improved rates of gradient descent in Section \ref{sec:GD}. In Section \ref{sec:PGD} we present a tight bound of the proximal-gradient method, based on the ideas in \cite{chen_improved_2022}. We conclude in Section \ref{sec:concl}.
\section{A Two-Point Characterization of PL}\label{sec:twopoint}

The classical characterization of \eqref{eq:PL} only requires one point $x\in \H$. The following result provides a two-point characterization, which will be central to our improved rates of gradient descent in Section \ref{sec:GD}. The result is inspired by standard arguments involving PL functions \cite{mazet_characterizations_2010}.

\begin{lemma}[Two-Point PL Characterization]\label{lem:2PointPL}
    Let $f\colon \H\to \R$ be $L$-smooth. It holds that $f$ satisfies \eqref{eq:PL} with parameter $\mu\in (0, L)$ if, and only if, for all $x, y\in \H$,
    \begin{equation*}\label{eq:2pointPL}
        f(y)-f(x)+\frac{\left[\sqrt{2\mu(f(y)-\inf f)}-L\left\|y-x+\frac{\nabla f(x)}{L}\right\|\right]_+^2}{2(L-\mu)}\le -\frac{\|\nabla f(x)\|^2}{2L}+\frac{L}{2}\left\|y-x+\frac{\nabla f(x)}{L}\right\|^2,
    \end{equation*}
    where $[~\cdot~]_+=\max\{~\cdot~, 0\}$.
\end{lemma}
\begin{proof}
    We prove the implication in both directions.
    \begin{itemize}[leftmargin=2.5em, labelwidth=2.8em, labelsep=0.7em, align=right]
        \ifdefined\fullwidthdisplay
            \let\fullwidthdisplay\relax
            \setlength{\mathindent}{15pt}
        \fi
        \item[$(\Leftarrow)$] This direction follows by setting $x=y$, in which case the inequality reduces to 
        \[
            \sqrt{2\mu(f(x)-\inf f)}\le \|\nabla f(x)\|,
        \]
        which is exactly \eqref{eq:PL}.
        
        \item[$(\Rightarrow)$] Assume \eqref{eq:PL} holds with parameter $\mu>0$. If $f(y)=\inf f$, the positive part correction vanishes, and the resulting inequality follows from smoothness. Therefore, assume $f(y)>\inf f$. 
        
        Fix any $r > 0$ and consider the trajectory
        \[
            \begin{cases}
                \dot y(t) &= r\frac{\nabla f(y(t))}{\|\nabla f(y(t))\|}\quad \text{for $t\in [0, 1]$}, \\
                y(0)&=y,
            \end{cases}
        \]
        and define $z=y(1)$. For all $t \in [0, 1]$,
        \[
        \frac{d}{dt}f(y(t)) = \langle \dot y(t), \nabla f(y(t)) \rangle = r\|\nabla f(y(t))\| \geq 0,
        \]
        so that $f$ is nondecreasing along the path, namely $f(y(t)) \geq f(y)$ for all $t \in [0, 1]$, and hence $f(y(t)) - \inf f > 0$. For any $t \in [0, 1]$, we can differentiate
        \[
        \frac{d}{dt} \sqrt{f(y(t)) - \inf f}  = \frac{ \langle \dot y(t), \nabla f(y(t)) \rangle}{2\sqrt{f(y(t)) - \inf f}} = \frac{r\|\nabla f(y(t))\|}{2\sqrt{f(y(t)) - \inf f}}.
        \]
        By the mean value theorem and \eqref{eq:PL}, there exists $\tau \in [0, 1]$ such that
        \[
        \sqrt{f(z) - \inf f} - \sqrt{f(y) - \inf f}=\sqrt{f(y(1)) - \inf f} - \sqrt{f(y(0)) - \inf f} =  \frac{r\|\nabla f(y(\tau))\|}{2\sqrt{f(y(\tau)) - \inf f}} \geq r\sqrt{\frac{\mu}{2}}.
        \]
        Further, $\|z - y\| = \|y(1) - y(0)\| \leq \sup_{t \in [0, 1]} \|\dot y(t)\| = r$. Using $L$-smoothness of $f$, we obtain that
        \begin{align*}
            \left(\sqrt{f(y) - \inf f} + r\sqrt{\frac{\mu}{2}}\right)^2
            \le f(z)-\inf f
            &\le f(x)-\inf f+\langle \nabla f(x), z-x\rangle +\frac{L}{2}\|z-x\|^2 \\
            &=f(x)-\inf f-\frac{1}{2L}\|\nabla f(x)\|^2+\frac{L}{2}\|z-x+\nabla f(x)/L\|^2.
        \end{align*}
        Now, $\|z-x+\nabla f(x)/L\|\le \|z-y\|+\|y-x+\nabla f(x)/L\|\le r+\|y-x+\nabla f(x)/L\|$, so that
        \[
            \left(\sqrt{f(y) - \inf f} + r\sqrt{\frac{\mu}{2}}\right)^2\le f(x)-\inf f-\frac{1}{2L}\|\nabla f(x)\|^2+\frac{L}{2}\left(r+\|y-x+\nabla f(x)/L\|\right)^2.
        \]
        This inequality holds true for all $r> 0$. It moreover holds for $r=0$, which corresponds to the descent lemma due to $L$-smoothness. As $L>\mu$, this is a convex quadratic, and optimizing in $r\ge 0$ yields
        \[
            r_*=\frac{\left[\sqrt{2\mu(f(y)-\inf f)}-L\left\|y-x+\frac{\nabla f(x)}{L}\right\|\right]_+}{L-\mu},
        \]
        which then yields the wanted inequality. \qedhere
    \end{itemize}
\end{proof}

\section{Improved Rates for Gradient Descent under PL}\label{sec:GD}

We consider the minimization problem 
\begin{equation}\tag{P}\label{eq:P}
    \min_{x\in \H}f(x),
\end{equation}
where $f\colon \H\to \R$ is an $L$-smooth function satisfying \eqref{eq:PL} with parameter $\mu>0$. A classical algorithm of choice is \textit{Gradient Descent}, given by, for $x_0\in \H$ and $k\ge 0$,
\begin{equation}\tag{GD}\label{alg:GD}
    x_{k+1}=x_k-\gamma_k\nabla f(x_k),
\end{equation}
where $(\gamma_k)$ is a sequence of step-sizes.

In the following result, we show novel convergence rates of Algorithm \eqref{alg:GD} under \eqref{eq:PL}. These rates are tight for small and large step-sizes, and we leave the question of a tight bound in the middle regime open. 

\begin{theorem}[Convergence Rate of GD under PL]\label{thm:GD}
    Let $f\colon \H\to \R$ be $L$-smooth and satisfy \eqref{eq:PL} with parameter $\mu\in (0, L)$. If $(\gamma_k)\subset (0, 2/L)$, then, for $K\ge 0$, 
    \[
        f(x_K)-\inf f\le \prod_{k=0}^{K-1}\phi(\gamma_k)\cdot (f(x_0)-\inf f),
    \]
    where 
    \[
        \phi(\gamma)=\begin{dcases}
            (1-\gamma\mu)^2\quad &\text{if $\gamma L\in (0, 1]$}, \\
            1-\gamma\mu\left(3-\gamma L-\frac{\mu}{L}\right)& \text{if $\gamma L\in \left[1, {2-\mu/L}\right]$}, \\
            (1-\gamma L)^2&\text{if $\gamma L\in \left[{2-\mu/L}, 2\right)$}.
        \end{dcases}
    \]
    This rate is tight, in the sense that there exists a problem that achieves it exactly, for constant step-sizes $\gamma_k L\equiv \gamma L\in \left(0, 1\right]\cup \left[2-\mu/L, 2\right)$.
\end{theorem}
\begin{proof}
    Consider one step of gradient descent $x^+=x-\gamma\nabla f(x)$ with step-size $\gamma\in (0, 2/L)$, and define $\eta=\min\{\gamma, 1/L\}$. By setting $y=x-\eta\nabla f(x)$ and using that $f$ is $\tfrac{1}{\eta}$-smooth, since $\tfrac{1}{\eta}\ge L$, in Lemma \ref{lem:2PointPL}, we obtain
    \[
        \left(1+\frac{\mu}{\frac{1}{\eta}-\mu}\right)\left(f\left(x-\eta\nabla f(x)\right)-\inf f\right)\le f(x)-\inf f-\frac\eta2\|\nabla f(x)\|^2,
    \]
    which may be rewritten as 
    \begin{equation}\label{eq:with_eta}
        f\left(x-\eta\nabla f(x)\right)-\inf f\le \left(1-\eta \mu\right)\left(f(x)-\inf f-\frac{\eta}{2}\|\nabla f(x)\|^2\right).
    \end{equation}
    The mapping
    \[
        \Psi\colon s\mapsto f(x-s\nabla f(x))-\frac{Ls^2}{2}\|\nabla f(x)\|^2
    \]
    is concave. Indeed, $z\mapsto f(z)-\frac{L}{2}\|z\|^2$ is concave by $L$-smoothness of $f$, so its restriction to $z=x-s\nabla f(x)$ is concave, and $\Psi$ is equal to this restriction up to an affine function of $s$. Specifically, it holds that, since $\frac{\eta}{\gamma}\in (0, 1]$,
    \begin{equation}\label{eq:canbestronger}
        \left(1-\frac{\eta}{\gamma}\right)\Psi(0)+\frac{\eta}{\gamma}\Psi(\gamma)\le \Psi(\eta),
    \end{equation}
    or equivalently,
    \[
        f(x-\gamma \nabla f(x))-\inf f-\frac{L\gamma^2}{2}\|\nabla f(x)\|^2\le \left(1-\frac{\gamma}{\eta}\right)(f(x)-\inf f)+\frac{\gamma}{\eta}\left(f(x-\eta\nabla f(x))-\inf f-\frac{L\eta^2}{2}\|\nabla f(x)\|^2\right).
    \]
    Specifically, using Equation \eqref{eq:with_eta}, we get that 
    \begin{align}
        f(x^+)-\inf f &\le \left(1-\frac{\gamma}{\eta}\right)(f(x)-\inf f)+\frac{\gamma}{\eta}(1-\eta \mu)(f(x)-\inf f)+\left(\frac{L\gamma^2}{2}-\frac{L\gamma \eta}{2}-\frac{(1-\eta\mu)\gamma}{2}\right)\|\nabla f(x)\|^2 \nonumber\\
        &= \left(1-\gamma\mu\right)(f(x)-\inf f)+\frac{\gamma}{2}\left(L(\gamma-\eta)-(1-\eta\mu)\right)\|\nabla f(x)\|^2. \label{eq:important}
    \end{align}
    We now split into the three given cases:
    \begin{itemize}[leftmargin=1.5em, labelwidth=2.8em, labelsep=0.7em, align=right]
        \ifdefined\fullwidthdisplay
            \let\fullwidthdisplay\relax
            \setlength{\mathindent}{15pt}
        \fi
        \item If $\gamma\in (0, 1/L]$, then $\eta=\gamma$, and Equation \eqref{eq:important} reduces to 
        \[
            f(x^+)-\inf f\le \left(1-\gamma\mu\right)\left((f(x)-\inf f)-\frac{\gamma}{2}\|\nabla f(x)\|^2\right),
        \]
        and the wanted rate is achieved by applying \eqref{eq:PL}.
        \item If $\gamma\in [1/L, (2-\mu/L)/L]$, then $\eta=1/L$ and $L(\gamma-\eta)-(1-\eta\mu)\le 0$. Applying \eqref{eq:PL} in Equation \eqref{eq:important} yields
        \begin{align*}
            f(x^+)-\inf f &\le\left(1-\gamma\mu\right)(f(x)-\inf f)+\frac{\gamma}{2}\left(L(\gamma-1/L)-(1-\mu/L)\right)\|\nabla f(x)\|^2 \\
            &\le\left(1-\gamma\mu+\gamma\mu\left(L(\gamma-1/L)-(1-\mu/L)\right)\right)(f(x)-\inf f),
        \end{align*}
        which rearranges to the wanted inequality.
        \item If $\gamma\in [(2-\mu/L)/L, 2/L)$, then $\eta=1/L$ and $L(\gamma-\eta)-(1-\eta\mu)\ge 0$. Applying $L$-smoothness in Equation \eqref{eq:important} yields 
        \begin{align*}
            f(x^+)-\inf f &\le \left(1-\gamma\mu\right)(f(x)-\inf f)+\frac{\gamma}{2}\left(L(\gamma-1/L)-(1-\mu/L)\right)\|\nabla f(x)\|^2 \\
            &\le \left(1-\gamma\mu+\gamma L(\gamma L-1)-\gamma L(1-\mu/L)\right)(f(x)-\inf f) \\
            &= \left(1-\gamma L\right)^2(f(x)-\inf f),
        \end{align*}
        as wanted.
    \end{itemize}
    To see the rate is tight for $\gamma L\in \left(0, 1\right]\cup \left[2-\mu/L, 2\right)$, consider the functions $f(x)=\frac\mu2 x^2$ and $f(x)=\frac L2x^2$.
\end{proof}

\begin{remark}
    For $\gamma L\in (1, 2-\mu/L)$, we can strengthen Equation \eqref{eq:canbestronger} and show that 
    \[
        \left(1-\frac{\eta}{\gamma}\right)\Psi(0)+\frac{\eta}{\gamma}\Psi(\gamma)\le \Psi(\eta)-\left(1-\frac{\eta}{\gamma}\right)\frac{\|\nabla f(x-\nabla f(x)/L)\|^2}{4L}.
    \]
    Retaining this quadratic term allows us to derive a slightly sharper upper bound. This refinement shows that the factor $(1-\gamma L)^2$ is exact for a small interval below $\tfrac{2-\mu/L}{L}$. As this improvement renders the proof significantly longer, we decided not to include it here. 
\end{remark}
\section{Proximal-Gradient Descent under PL}\label{sec:PGD}

We now consider the problem 
\begin{equation}\tag{P-Composite}\label{eq:PComposite}
    \min_{x\in \H}\{F(x)=f(x)+h(x)\},
\end{equation}
where $f$ is $L$-smooth and $m$-weakly convex (namely $f+\tfrac{m}{2}\|\cdot\|^2$ is convex) and $h$ is proper, lower semicontinuous and convex. We assume $F$ satisfies a subgradient PL inequality with parameter $\mu>0$, namely that
\begin{equation}\tag{$\text{PL}_\partial$}\label{eq:PLsub}
    F(z)-\inf F\le \frac{1}{2\mu}\dist(0, \nabla f(z)+\partial h(z))^2\quad \text{for all $z\in \dom(F)$},
\end{equation}
where $\partial h(z)$ is the convex subdifferential of $h$ at $z$. This subgradient version of \eqref{eq:PL} has been studied, for instance, in \cite{bolte_error_2017,garrigos_convergence_2023,kong_linear_2025,liao_error_2024}. Other variants in the nonsmooth case were proposed in \cite{karimi_linear_2016,kong_linear_2025}, though stronger than the present variant. 

A classical algorithm to tackle Problem \eqref{eq:PComposite} is the one of \textit{Proximal-Gradient Descent}, given by, for $x_0\in \dom(F)$ and $k\ge 0$,
\begin{equation}\tag{PGD}\label{alg:PGD}
    x_{k+1}=\prox_{\gamma_k h}(x_k-\gamma_k \nabla f(x_k)), \quad \prox_{\gamma h}(x)=\argmin_{z\in \H}\left\{h(z)+\frac{1}{2\gamma}\|z-x\|^2\right\}.
\end{equation}
When $h\equiv 0$, the problem boils down to Problem \eqref{eq:P}, the subgradient PL inequality \eqref{eq:PLsub} reduces to the standard PL inequality \eqref{eq:PL}, and the algorithm reduces to Algorithm \eqref{alg:GD}. When $f\equiv 0$, the algorithm reduces to the Proximal-Point Algorithm, whose tight rate was studied in \cite[Theorem 9]{chen_improved_2022}, of which we draw inspiration in the following proof. The composite setting under Inequality \eqref{eq:PLsub} was studied in \cite{kong_linear_2025} using ideas from PEP, though they did not obtain tight rates.

\begin{theorem}[Convergence Rate of PGD under Subgradient PL]\label{thm:PGD}
    Let $f\colon \H\to \R$ be $L$-smooth and $m$-weakly convex for $m\in [-L, L]$, let $h\colon \H\to \R\cup \{+\infty\}$ be proper, lower semicontinuous and convex, and assume $F\equiv f+h$ satisfies Inequality \eqref{eq:PLsub} with parameter $\mu>0$. If $(x_k)$ is generated by Algorithm \eqref{alg:PGD} with step-sizes $(\gamma_k)\subset (0, 1/L]$, then, for $K\ge 0$,
    \[
        F(x_K)-\inf F\le \prod_{k=0}^{K-1}\left(\frac{1+\gamma_km}{1+\gamma_km+\gamma_k\mu}\right)^2\cdot (F(x_0)-\inf F).
    \]
    If $m\ge-\mu$, this rate is tight, in the sense that there exists a problem that achieves it exactly. 
\end{theorem}

\begin{proof}
    First, consider one step of proximal-gradient descent $x^+=\prox_{\gamma h}(x-\gamma \nabla f(x))$ with step-size $\gamma\in (0, 1/L]$. We define the quadratic upper-model error of $f$ at $x$ as 
    \[
        R_x\colon z\mapsto f(x)-f(z)+\langle \nabla f(x), z-x\rangle +\frac{1}{2\gamma}\|z-x\|^2.
    \]
    We note that, by definition,
    \begin{align*}
        x^+
        &=\prox_{\gamma h}(x-\gamma \nabla f(x)) 
        =\argmin_{z\in \H}\left\{h(z)+\frac{1}{2\gamma}\|z-x+\gamma \nabla f(x)\|^2\right\} \\
        &=\argmin_{z\in \H}\left\{F(z)-f(z)+\frac{1}{2\gamma}\|z-x\|^2+\langle \nabla f(x), z-x\rangle+\frac\gamma2 \|\nabla f(x)\|^2\right\} 
        =\argmin_{z\in \H}\{F(z)+R_x(z)\}.
    \end{align*}
    As $f$ has curvature in $[-m, L]$, it holds true that $R_x$ has curvature in $[\tfrac1\gamma-L, m+\tfrac1\gamma]$, and since $\gamma\le \frac1L$, $R_x$ is convex and $M$-smooth for $M=m+\tfrac{1}{\gamma}\ge m+L\ge 0$. If $M=0$, then $R_x\equiv 0$, so that $x^+$ minimizes $F$, and hence the sought factor is $0$. Therefore, assume $M>0$. 
    
    By $L$-smoothness of $f$ and since $\tfrac{1}{\gamma}\ge L$, $R_x\ge 0$, and since $R_x(x)=0$, it holds that $x\in \argmin R_x$ and $\min R_x=0$. Following the ideas from \cite[Appendix B.2]{chen_improved_2022}, we introduce a time-varying envelope
    \[
        z_t=\argmin_{z\in \H}\left\{F(z)-\inf F+\frac{R_x(z)}{t}\right\}\quad \text{and}\quad E(t)=\min_{z\in \H}\left\{F(z)-\inf F+\frac{R_x(z)}{t}\right\}=F(z_t)-\inf F+\frac{R_x(z_t)}{t}.
    \]
    First, note that $z_t$ is well-defined: the objective $F-\inf F+\frac{R_x}{t}=(F-\inf F+R_x)+(\tfrac1t-1)R_x$ is the sum of a $\tfrac1\gamma$-strongly convex function and a convex function, thus strongly convex and hence with a unique minimizer. Moreover, $z_1=x^+$. By definition of $z_t$, using $R_x\ge 0$ and $R_x(x)=0$, we get
    \begin{equation}\label{eq:EleF}
        F(z_t)-\inf F=E(t)-\frac{R_x(z_t)}{t}\le E(t)\le F(x)-\inf F+\frac{R_x(x)}{t}=F(x)-\inf F.
    \end{equation}
    First-order optimality yields that $-\tfrac{\nabla R_x(z_t)}{t}\in \nabla f(z_t)+\partial h (z_t)$, so that, by \eqref{eq:PLsub} and $M$-smoothness of $R_x$,
    \begin{equation}\label{eq:FleR}
        F(z_t)-\inf F\le \frac{1}{2\mu t^2}\|\nabla R_x(z_t)\|^2\le \frac{M}{\mu t^2}R_x(z_t),
    \end{equation}
    which, combined with the definition of $E(t)$, yields
    \begin{equation}\label{eq:bounds_E}
        E(t)=F(z_t)-\inf F+\frac{R_x(z_t)}{t}\le \left(\frac{M}{\mu t^2}+\frac1t\right)R_x(z_t).
    \end{equation}
    Now, we note that, for any $s\in (0, 1]$, 
    \begin{equation}\label{eq:diff}
        E(s)\le F(z_t)-\inf F+\frac{R_x(z_t)}{s}=E(t)+\left(\frac{1}{s}-\frac1t\right)R_x(z_t).
    \end{equation}
    Moreover, for $0<s< t\le 1$, $F(z)-\inf F+\tfrac{R_x(z)}{s}\ge F(z)-\inf F+\tfrac{R_x(z)}{t}$ for all $z\in \H$, and minimizing both sides yields $E(s)\ge E(t)$. In particular, by definition of $E(t)$ and by Equations \eqref{eq:EleF} and \eqref{eq:diff},
    \[
        0\le E(s)-E(t)\le \left(\frac{1}{s}-\frac1t\right)R_x(z_t)\le \left(\frac{1}{s}-\frac1t\right)E(t)\le \left(\frac{1}{s}-\frac1t\right)(F(x)-\inf F).
    \]
    As such, on any interval $[a, b]\subset (0, 1]$, $E$ is Lipschitz-continuous and therefore differentiable almost everywhere. At any interior point of differentiability $s\in (a, b)$, the right-hand side of Equation \eqref{eq:diff}, as a function of $s$, provides an upper bound on $E$ and coincides at $s=t$, so that $E'(t)=-\tfrac{R_x(z_t)}{t^2}$. As such, by Equation \eqref{eq:bounds_E},
    \[
        \frac{d}{dt}[(M+\mu t)E(t)]=\mu E(t)-\frac{M+\mu t}{t^2}R_x(z_t)\le 0,
    \]
    so that $t\mapsto (M+\mu t)E(t)$ is nonincreasing. In particular, using Equation \eqref{eq:EleF}, 
    \[
        (M+\mu t)(F(x)-\inf F)\ge (M+\mu t)E(t)\ge (M+\mu)E(1)\implies E(1)\le \frac{M}{M+\mu}(F(x)-\inf F),
    \]
    where the implication follows by taking the limit $t\to 0$. By Equation \eqref{eq:FleR} at $t=1$, we get $F(x^+)-\inf F\le \tfrac{M}{\mu}R_x(x^+)$, so that
    \[
        \left(1+\frac{\mu}{M}\right)(F(x^+)-\inf F)\le F(x^+)-\inf F+R_x(x^+)=E(1)\le \frac{M}{M+\mu}(F(x)-\inf F).
    \]
    Recalling that $M=\tfrac{1}{\gamma}+m$ yields the wanted estimate for $\gamma\in (0, 1/L]$. 

    To see that the rate is tight, consider $f(x)=\tfrac{-m}{2}x^2$ and $h(x)=\tfrac{\mu+m}{2}x^2$. Then 
    \[
        x^+=\prox_{\gamma h}(x-\gamma \nabla f(x))=\prox_{\gamma h}((1+\gamma m)x)=\frac{(1+\gamma m)x}{1+\gamma(\mu+m)},
    \]
    so that 
    \[
        F(x^+)-\inf F=\left(\frac{1+\gamma m}{1+\gamma(\mu+m)}\right)^2(F(x)-\inf F),
    \]
    proving tightness. 
\end{proof}
\section{Conclusion}\label{sec:concl}

In this work, we developed a novel two-point inequality characterizing functions satisfying a PL inequality. We used this characterization to provide novel convergence rates of gradient descent under smoothness and PL. These rates match the convergence rates of gradient descent under smoothness and strong convexity for certain step-sizes. Following ideas from \cite{chen_improved_2022}, we also provide a tight analysis of proximal-gradient descent for composite objectives satisfying PL. To the best of our knowledge, our results improve upon the literature for both methods in the studied regimes, and are the first to establish that they perform no worse on functions satisfying PL than on strongly convex functions, at least for certain step-sizes.

\textbf{Future Work.} We leave open the questions of tight rates for gradient descent in the middle regime $\gamma L\in (1, 2-\mu/L)$, and for proximal-gradient descent for large step-sizes $\gamma L>1$. For the latter, we note that \cite{kong_linear_2025} obtain rates in that regime, though do not prove tightness. We moreover hope the two-point characterization provided in Lemma \ref{lem:2PointPL} might be a first step towards developing interpolation conditions for functions satisfying PL.

\textbf{Acknowledgments.} Daniel Cortild acknowledges the support of the Clarendon Fund Scholarships.

{
\small
\setlength{\bibsep}{0pt}
\bibliographystyle{abbrv}
\bibliography{ref_DC_Short}

@article{abbaszadehpeivasti_conditions_2023,
	title        = {{Conditions for Linear Convergence of the Gradient Method for Non-Convex Optimization}},
	author       = {Abbaszadehpeivasti, Hadi and {de Klerk}, Etienne and Zamani, Moslem},
	year         = 2023,
	journal      = {Optimization Letters},
	volume       = 17,
	number       = 5,
	pages        = {1105--1125}
}

@article{abbaszadehpeivasti_exact_2022,
	title        = {{The Exact Worst-Case Convergence Rate of the Gradient Method with Fixed Step Lengths for {{L}}-Smooth Functions}},
	author       = {Abbaszadehpeivasti, Hadi and {de Klerk}, Etienne and Zamani, Moslem},
	year         = 2022,
	journal      = {Optimization Letters},
	volume       = 16,
	number       = 6,
	pages        = {1649--1661}
}

@article{attouch_proximal_2010,
	title        = {{Proximal {{Alternating Minimization}} and {{Projection Methods}} for {{Nonconvex Problems}}: {{An Approach Based}} on the {{Kurdyka-Łojasiewicz Inequality}}}},
	author       = {Attouch, Hédy and Bolte, Jérôme and Redont, Patrick and Soubeyran, Antoine},
	year         = 2010,
	journal      = {Mathematics of Operations Research},
	volume       = 35,
	number       = 2,
	pages        = {438--457}
}

@article{bolte_error_2017,
	title        = {{From Error Bounds to the Complexity of First-Order Descent Methods for Convex Functions}},
	author       = {Bolte, Jérôme and Nguyen, Trong Phong and Peypouquet, Juan and Suter, Bruce W},
	year         = 2017,
	journal      = {Mathematical Programming},
	volume       = 165,
	pages        = {471--507}
}

@inproceedings{chen_improved_2022,
	title        = {{Improved Analysis for a Proximal Algorithm for Sampling}},
	author       = {Chen, Yongxin and Chewi, Sinho and Salim, Adil and Wibisono, Andre},
	year         = 2022,
	booktitle    = {Proceedings of {{Thirty Fifth Conference}} on {{Learning Theory}}},
	pages        = {2984--3014}
}

@article{drori_performance_2014,
	title        = {{Performance of First-Order Methods for Smooth Convex Minimization: A Novel Approach}},
	author       = {Drori, Yoel and Teboulle, Marc},
	year         = 2014,
	journal      = {Mathematical Programming},
	volume       = 145,
	number       = 1,
	pages        = {451--482}
}

@article{frankel_splitting_2015,
	title        = {{Splitting {{Methods}} with {{Variable Metric}} for {{Kurdyka}}–{{Łojasiewicz Functions}} and {{General Convergence Rates}}}},
	author       = {Frankel, Pierre and Garrigos, Guillaume and Peypouquet, Juan},
	year         = 2015,
	journal      = {Journal of Optimization Theory and Applications},
	volume       = 165,
	number       = 3,
	pages        = {874--900}
}

@article{garrigos_convergence_2023,
	title        = {{Convergence of the Forward-Backward Algorithm: Beyond the Worst-Case with the Help of Geometry}},
	author       = {Garrigos, Guillaume and Rosasco, Lorenzo and Villa, Silvia},
	year         = 2023,
	journal      = {Mathematical Programming},
	volume       = 198,
	number       = 1,
	pages        = {937--996}
}

@article{goujaud_pepit_2024,
	title        = {{{{PEPit}}: Computer-Assisted Worst-Case Analyses of First-Order Optimization Methods in {{Python}}}},
	author       = {Goujaud, Baptiste and Moucer, Céline and Glineur, François and Hendrickx, Julien M. and Taylor, Adrien B. and Dieuleveut, Aymeric},
	year         = 2024,
	journal      = {Mathematical Programming Computation},
	volume       = 16,
	number       = 3,
	pages        = {337--367}
}

@misc{hong_multistep_2026,
	title        = {{Multi-{{Step Performance Estimation}} for {{Gradient Descent}} under the {{Polyak Lojasiewicz Condition}}}},
	author       = {Hong, Wanli and Ling, Shuyang},
	year         = 2026,
	note         = {arXiv preprint arXiv:2611.06713}
}

@inproceedings{karimi_linear_2016,
	title        = {{Linear {{Convergence}} of {{Gradient}} and {{Proximal-Gradient Methods Under}} the {{Polyak-Lojasiewicz Condition}}}},
	author       = {Karimi, Hamed and Nutini, Julie and Schmidt, Mark},
	year         = 2016,
	booktitle    = {Machine {{Learning}} and {{Knowledge Discovery}} in {{Databases}}},
	pages        = {795--811},
	editor       = {Frasconi, Paolo and Landwehr, Niels and Manco, Giuseppe and Vreeken, Jilles}
}

@misc{karimi_polyaklojasiewicz_2026,
	title        = {{The {{Polyak-Łojasiewicz Paper}}: {{A}} 10-{{Year Retrospective}}}},
	author       = {Karimi, Hamed and Nutini, Julie and Schmidt, Mark},
	year         = 2026,
	note         = {arXiv preprint arXiv:2611.17745}
}

@misc{kassing_optimal_2026,
	title        = {{Optimal {{Asymptotic Rates}} for ({{Stochastic}}) {{Gradient Descent}} under the {{Local PL-Condition}}: {{A Geometric Approach}}}},
	author       = {Kassing, Sebastian and Kruse, Thomas},
	year         = 2026,
	note         = {arXiv preprint arXiv:2605.14663}
}

@article{kong_linear_2025,
	title        = {{Linear Convergence of the Proximal Gradient Method for Composite Optimization under the {{Polyak-Łojasiewicz}} Inequality and Its Variant}},
	author       = {Kong, Qingyuan and Jiang, Rujun and He, Yihan},
	year         = 2026,
	journal      = {Optimization Letters},
	volume       = 20,
	number       = 3,
	pages        = {537--557}
}

@inproceedings{liao_error_2024,
	title        = {{Error Bounds, {{PL}} Condition, and Quadratic Growth for Weakly Convex Functions, and Linear Convergences of Proximal Point Methods}},
	author       = {Liao, Feng-Yi and Ding, Lijun and Zheng, Yang},
	year         = 2024,
	booktitle    = {Proceedings of the 6th {{Annual Learning}} for {{Dynamics}} \& {{Control Conference}}},
	pages        = {993--1005}
}

@article{mazet_characterizations_2010,
	title        = {{Characterizations of {{Łojasiewicz}} Inequalities: {{Subgradient}} Flows, Talweg, Convexity}},
	author       = {Mazet, Laurent and Ley, Olivier and Daniilidis, Aris and Bolte, Jérôme},
	year         = 2010,
	journal      = {Transactions of the American Mathematical Society}
}

@article{NASLojasiewicz1963,
	title        = {{Triangulation of Semi-Analytic Sets}},
	author       = {Lojasiewicz, Stanislaw},
	year         = 1964,
	journal      = {Annali della Scuola Normale Superiore di Pisa, Classe di Scienze},
	series       = 3,
	volume       = 18,
	number       = 4,
	pages        = {449--474}
}

@article{polyak_gradient_1963,
	title        = {{Gradient Methods for the Minimisation of Functionals}},
	author       = {Polyak, B. T.},
	year         = 1963,
	journal      = {USSR Computational Mathematics and Mathematical Physics},
	volume       = 3,
	number       = 4,
	pages        = {864--878}
}

@article{rotaru_exact_2024,
    title       = {{Exact Worst-Case Convergence Rates of Gradient Descent: A Complete Analysis for All Constant Stepsizes over Nonconvex and Convex Functions}},
    author      = {Rotaru, Teodor and Glineur, Fran{\c{c}}ois and Patrinos, Panagiotis},
    journal     = {Mathematical Programming},
    pages       = {1--67},
    year        = {2026}
}

@article{rubbens_constructive_2026,
	title        = {{A Constructive Approach to Strengthen Algebraic Descriptions of Function and Operator Classes}},
	author       = {Anne Rubbens and Julien M. Hendrickx and Adrien Taylor},
	year         = 2026,
	month        = {Jul},
	journal      = {Journal of Nonsmooth Analysis and Optimization},
	volume       = 6,
	id           = 1
}

@article{taylor_exact_2017,
	title        = {{Exact {{Worst-Case Performance}} of {{First-Order Methods}} for {{Composite Convex Optimization}}}},
	author       = {Taylor, Adrien B. and Hendrickx, Julien M. and Glineur, François},
	year         = 2017,
	journal      = {SIAM Journal on Optimization},
	volume       = 27,
	number       = 3,
	pages        = {1283--1313}
}

@article{taylor_exact_2018,
	title        = {{Exact {{Worst-Case Convergence Rates}} of the {{Proximal Gradient Method}} for {{Composite Convex Minimization}}}},
	author       = {Taylor, Adrien B. and Hendrickx, Julien M. and Glineur, François},
	year         = 2018,
	journal      = {Journal of Optimization Theory and Applications},
	volume       = 178,
	number       = 2,
	pages        = {455--476}
}

@article{uschmajew_note_2022,
	title        = {{A {{Note}} on the {{Optimal Convergence Rate}} of {{Descent Methods}} with {{Fixed Step Sizes}} for {{Smooth Strongly Convex Functions}}}},
	author       = {Uschmajew, André and Vandereycken, Bart},
	year         = 2022,
	journal      = {Journal of Optimization Theory and Applications},
	volume       = 194,
	number       = 1,
	pages        = {364--373}
}
}

\end{document}